\documentclass[11pt]{amsart}
\usepackage[T1]{fontenc}
\usepackage{lmodern,amsmath,amssymb,mathtools,mathrsfs}
\usepackage[a4paper,hmargin=29mm,vmargin=27mm]{geometry}
\usepackage[expansion=false]{microtype}
\usepackage[hidelinks,bookmarksnumbered=true]{hyperref}
\newtheorem{theorem}{Theorem}[section]
\newtheorem{proposition}[theorem]{Proposition}
\newtheorem{lemma}[theorem]{Lemma}
\newtheorem{corollary}[theorem]{Corollary}
\theoremstyle{remark}
\newtheorem{remark}[theorem]{Remark}
\newtheorem{example}[theorem]{Example}
\newcommand{\C}{\mathbb C}
\newcommand{\Q}{\mathbb Q}
\newcommand{\Z}{\mathbb Z}
\newcommand{\m}{\mathfrak m}
\newcommand{\cD}{\mathscr D}
\newcommand{\wt}{\operatorname{wt}}
\newcommand{\ord}{\operatorname{ord}}
\newcommand{\gr}{\operatorname{gr}}
\newcommand{\ceil}[1]{\left\lceil#1\right\rceil}
\newcommand{\N}{\widetilde I}
\newcommand{\V}{\widetilde V}
\title[Left continuity of Hodge ideals]{Left continuity of Hodge ideals for weighted homogeneous isolated singularities}
\author{Mingyi Zhang}
\address{Primary affiliation:
Center for Mathematics and Interdisciplinary Sciences, Fudan University, Shanghai 200433, China}
\curraddr{
\textsc{Shanghai Institute for Mathematics and Interdisciplinary Sciences (SIMIS), Shanghai 200433, China}}
\email{mingyizhang@simis.cn}
\date{}
\subjclass[2020]{14F10, 32S25, 32S35}
\keywords{Hodge ideals, microlocal $V$-filtration, weighted homogeneous singularities}
\hypersetup{pdftitle={Left continuity of Hodge ideals for weighted homogeneous isolated singularities},pdfauthor={Mingyi Zhang}}

\begin{document}
\begin{abstract}
Let $D\subset\C^n$, $n\geq2$, be a reduced hypersurface with a weighted homogeneous isolated singularity at the origin. For any integer $p\geq0$ and rational number $0<\alpha\leq1$, we prove that the Hodge ideal $I_{p+1}(\alpha D)$ agrees at the origin with $\V^{p+1+\alpha}\mathcal O$ if and only if $\V^{p+\alpha}\mathcal O$ is a power of the maximal ideal. This proves Conjecture~E of our earlier paper on the Hodge filtration of $\Q$-divisors. In particular, if the $(p+1)$-st Hodge ideal is left continuous at $\alpha$, then so are all the preceding Hodge ideals. In this case the ideal at level $p$ is a power $\m^a$ of the maximal ideal, and the ideal at level $p-j$ is $\m^{\max\{a-j(d-1),0\}}$ for $0\leq j\leq p$, where $d$ is the multiplicity of $D$. We also give a criterion for left continuity in terms of finitely many values of the Hodge ideal.
\end{abstract}
\maketitle

\section{Introduction}

Consider the cusp $D=(x^2+y^3=0)$ in $\C^2$. For a rational number $5/6<c\leq 1$, the first three Hodge ideals at the origin are
\begin{align*}
 I_0(cD)&=(x,y),\\
 I_1(cD)&=(x^2,xy,y^3),\\
 I_2(cD)&=(x^3,x^2y^2,xy^3,y^4-(2c+1)x^2y).
\end{align*}
This example was computed by Musta\c t\u a and Popa for $c$ close to $1$ in \cite[Example~10.5]{MP19}. We give the computation for the indicated interval in Example~\ref{ex:cusp}. The last ideal varies with $c$. Indeed, the coefficients of $y^4$ and $x^2y$ in its elements form the line spanned by $(1,-2c-1)$ in $\C^2$.

Notice that the first two ideals are independent of $c$. However, membership in $I_0(cD)$ is determined by the order of vanishing, whereas $x^2$ belongs to $I_1(cD)$ and $y^2$ does not. Does this difference between $I_0$ and $I_1$ account for the variation of $I_2$?

Let $R=\C\{x_1,\ldots,x_n\}$, $n\geq 2$, and let $\m$ be its maximal ideal. Suppose that $f\in\m^2$ has an isolated critical point at the origin and is weighted homogeneous of degree one with respect to positive rational weights $w_1,\ldots,w_n$ in some local coordinates. Set $D=\operatorname{div}(f)$ and $d=\ord_{\m}f$. 

For $0<c\leq 1$ rational, we use the notation
\[
 I_j(c)=I_j(cD)_0,\qquad \N_j(c)=\V^{j+c}R,
\]
where $\V$ is the microlocal $V$-filtration of $f$. In the notation of Schnell and Yang, $\N_j(c)=\mathcal I_{j,-c}(D)_0$ by \cite[Corollary~3.8]{SY}. Musta\c t\u a and Popa showed that the two ideals have the same image in $R/(f)$ \cite[Theorem~A$'$]{MP20}. For the analytic formulation see also \cite[Theorem~2.4 and Corollary~2.5]{JKSY}. We are interested in their equality in $R$.

Fix $\alpha\in(0,1]\cap\Q$. In \cite[Proposition~D]{Zha} we proved that if $I_p(\alpha)=\N_p(\alpha)$ is a power of $\m$, then $I_{p+1}(\alpha)=\N_{p+1}(\alpha)$. We proved the converse for $p=0$ in \cite[Proposition~4.5]{Zha} and asked whether it holds for every $p$. The following theorem answers this question and proves \cite[Conjecture~E]{Zha}.

\begin{theorem}\label{thm:main}
For any integer $p\geq 0$, the following conditions are equivalent.
\begin{enumerate}
\item[\rm (i)] $I_{p+1}(\alpha)=\N_{p+1}(\alpha)$.
\item[\rm (ii)] $\N_p(\alpha)=\m^a$ for some integer $a\geq 0$.
\item[\rm (iii)] $I_p(\alpha)=\N_p(\alpha)=\m^a$ for some integer $a\geq 0$.
\end{enumerate}
If these conditions hold, then for all rational $c$ sufficiently close to $\alpha$ on the left, including $\alpha$, we have
\begin{equation}\label{eq:lower}
 I_{p-j}(c)=\N_{p-j}(c)=\m^{\max\{a-j(d-1),0\}},
 \qquad 0\leq j\leq p .
\end{equation}
Here $\m^0=R$.
\end{theorem}

We say that $I_k$ is \emph{left continuous at $\alpha$} if $I_k(c)=I_k(\alpha)$ for every rational $c$ in some interval $(\alpha-\delta,\alpha]$. Davis and Yang proved that this is equivalent to $I_k(\alpha)=\N_k(\alpha)$ \cite[Corollary~1.4]{DY}. In the next corollary it suffices to compare $I_{p+1}(\alpha)$ with $I_{p+1}(c)$ at one point $c<\alpha$ sufficiently close to $\alpha$. We give a direct proof using the graph module.

\begin{corollary}\label{cor:descent}
For each $p\geq0$ there exists $0<\delta<\alpha$ such that, for every rational $0<\epsilon<\delta$,
\[
 I_{p+1}(\alpha-\epsilon)=I_{p+1}(\alpha)
 \quad\Longleftrightarrow\quad
 \N_p(\alpha)=\m^a\ \text{for some }a\geq0 .
\]
In this case \eqref{eq:lower} holds for all rational $c\in(\alpha-\delta,\alpha]$.
\end{corollary}

We can also fix the interval in advance. Put $M=p+1$.
In the coordinates of Lemma~\ref{lem:norm}, let $U=(\alpha-\delta_0,\alpha]\cap\Q$,
where $0<\delta_0<\alpha$, and suppose the monomial ideals
\[
 B_j(c)=\left(x^\nu\ \bigg|\ \sum_i w_i(\nu_i+1)\geq c+j\right),
 \qquad 0\leq j\leq M,
\]
are independent of $c\in U$. Such an interval exists by the discreteness
of the weights.

\begin{corollary}[A criterion using finitely many points]\label{cor:finite}
Let $m$ be the first index $j<M$ for which
$I_j(\alpha)$ is a proper ideal. If there is no such index, put
$m=M$. Set $q=M-m$. The following are equivalent.
\begin{enumerate}
\item[\rm (i)] There are $q+1$ distinct points of $U$ at which $I_M(c)$
has the same value.
\item[\rm (ii)] $I_M(c)=\N_M(\alpha)$ for every $c\in U$.
\item[\rm (iii)] $\N_{M-1}(\alpha)$ is a power of $\m$.
\end{enumerate}
Under these conditions \eqref{eq:lower} holds for every $c\in U$.
\end{corollary}

The points in \textup{(i)} need not include $\alpha$. In particular,
if $I_M$ is nonconstant on $U$, each value occurs at most $q$ times.
When $q=1$, agreement at any two distinct points suffices.
To see where the number $q+1$ comes from, recall that
\[
 g\in I_j(c)\quad\Longrightarrow\quad
 f\partial_i g-(c+j)g\partial_i f\in I_{j+1}(c).
\]
Starting with $I_m(c)$, which is independent of $c$ on $U$, we
obtain polynomials in $c$ of degree at most $q$ after $q$ steps.
This explains the interpolation argument in Lemma~\ref{lem:parameter}.

The more difficult question is how to recover information about
$I_{M-1}$ from the constancy of $I_M$. We use the two highest
coefficients of the polynomials obtained by differentiating in a fixed direction. The leading coefficient is a
product of partial derivatives times the original element. The
next one involves the Hessian of $f$. For unequal weights, the
main point is to rule out a possible socle element in the Milnor
algebra. For this we need only consider monomials of the least ordinary
degree in a certain monomial ideal (Lemma~\ref{lem:range}).

\subsection*{Acknowledgements}
The author is grateful to Ruijie Yang for our discussions of my conjecture. In the course of these discussions, Yang recognized that the criterion for left continuity in his joint work with Dougal Davis \cite[Corollary~1.4]{DY} could help prove the conjecture. 

\medskip
\noindent\textit{Use of AI.}
The author used Codex (OpenAI) to simplify and check the proof and to
assist in preparing the manuscript. In particular, Codex helped me
derive the two inclusions in Lemma~\ref{lem:polar} from the two
highest coefficients of a polynomial in the parameter.
The author takes full responsibility for the paper.

\section{Preliminaries}\label{sec:prelim}

\subsection{Weights and the Jacobian ideal}
Write $f_i=\partial_i f$, $f_{ij}=\partial_i\partial_j f$, and $J=(f_1,\ldots,f_n)$. We will use Euler's formula
\begin{equation}\label{eq:euler}
 f=\sum_{i=1}^n w_i x_i f_i.
\end{equation}
For a monomial $x^\nu$ put $\wt(x^\nu)=\sum_i w_i\nu_i$. We set
\[
 \sigma=\sum_i w_i,\qquad L=\min_i w_i,\qquad W=\max_i w_i,\qquad
 H_s=(x^\nu\mid \wt(x^\nu)\geq s).
\]
In particular $H_s=R$ for $s\leq0$. Our convention is that the weight of a function does not include the shift $\sigma$ coming from $dx_1\wedge\cdots\wedge dx_n$.

Positive real weights give the same class of germs. Indeed, positivity
makes the support of $f$ finite. The equations
$\sum_i\nu_i w_i=1$ for $x^\nu$ in this support define an affine
space over $\Q$. Its rational points are dense in its real points
by Gaussian elimination, so we can choose a positive rational solution.

\begin{lemma}\label{lem:norm}
After an analytic change of coordinates we may assume that $W\leq1/2$ and that the variables of weight $1/2$ occur only in a nondegenerate sum of squares. For a variable $z$ of weight $W$, we then have
\begin{equation}\label{eq:axis}
 f_{zz}\ne0,\qquad d=\ceil{1/W},\qquad (d-1)W+L\leq1 .
\end{equation}
\end{lemma}

\begin{proof}
The quadratic part pairs only spaces of complementary weights. Its radical is therefore graded. Choose coordinates $y$ on the radical and $u$ on a graded complement. Solve $f_u=0$ for $u=\psi(y)$ by the implicit function theorem. Uniqueness implies that $\psi$ commutes with the weighted dilations, so $h(y)=f(\psi(y),y)$ is weighted homogeneous of degree one. After translating $u$ by $\psi(y)$, we have
\[
 f=h(y)+u^{\mathsf t}A(u,y)u
\]
with $A$ symmetric and $A(0,0)$ invertible. A constant linear change makes $A(0,0)$ the identity. Replacing $u$ by $A(u,y)^{1/2}u$ splits off the squares, to which we assign weight $1/2$.

If any variables remain, $h$ has an isolated critical point and order at least three, since the quadratic part of $f$ vanishes on the radical and $\psi$ has no linear term. A variable of weight at least $1/2$ would give a critical axis. In fact, a partial derivative nonzero on that axis would require a monomial of degree at least three containing at least two copies of the variable. This proves the first assertion.

Every monomial of $f$ has degree at least $\ceil{1/W}$. On the $z$-axis some partial derivative is nonzero, so $f$ contains a term $z^{e-1}x_i$ with $(e-1)W+w_i=1$, possibly with $x_i=z$. Thus $e-1<1/W\leq e$, which gives \eqref{eq:axis}, including $f_{zz}\ne0$ in view of the form of the quadratic part.
\end{proof}

We use these coordinates from now on. All the ideals in Theorem~\ref{thm:main} are preserved under analytic changes of coordinates.

\subsection{Two formulas for the ideals}
We recall the formulas in the weighted homogeneous case and specify our indexing. Locally the Hodge filtration on the left $\cD$-module $R[f^{-1}]f^{-c}$ is given by
\[
 F_j\big(R[f^{-1}]f^{-c}\big)=I_j(c)f^{-c-j}\qquad(j\geq0).
\]
Here we use that $D$ is reduced and $0<c\leq1$. To compare with \cite{Zha}, we identify $R[f^{-1}]f^{1-c}$ with $R[f^{-1}]f^{-c}$ by sending $f^{1-c}$ to $f\cdot f^{-c}$.

For the graph embedding of $f$, let $\delta_f$ denote the class of $1/(f-t)$ and put
\[
 \widetilde{\mathcal B}_f=R[\partial_t,\partial_t^{-1}]\delta_f,\qquad
 F_j\widetilde{\mathcal B}_f=\bigoplus_{i\leq j}R\partial_t^i\delta_f .
\]
We use the decreasing Kashiwara--Malgrange filtration $V$ along $t=0$, with $\partial_t t-\beta$ nilpotent on $\gr_V^\beta$. The filtration induced on $\gr^F_0\widetilde{\mathcal B}_f=R\delta_f$ is denoted by $\V$. Equivalently, $\N_j(c)$ consists of the coefficients of $\partial_t^j\delta_f$ in $F_j V^c\widetilde{\mathcal B}_f$, since $\partial_t$ lowers the $V$-index by one.

Put $B_j(c)=H_{c+j-\sigma}$ for $j\in\Z$, and set
\[
 P_{b,i}(g)=f\partial_i g-b f_i g .
\]
Thus $\partial_i(gf^{-b})=P_{b,i}(g)f^{-b-1}$.

\begin{proposition}\label{prop:rec}
For $0<c\leq1$ rational we have $I_0(c)=\N_0(c)=B_0(c)$ and, for $j\geq0$,
\begin{align}
 I_{j+1}(c)&=B_{j+1}(c)+f I_j(c)
 +\big(P_{c+j,i}(g)\mid g\in I_j(c),\ 1\leq i\leq n\big),\label{eq:I}\\
 \N_{j+1}(c)&=B_{j+1}(c)+J\N_j(c).\label{eq:N}
\end{align}
\end{proposition}

\begin{proof}
By \cite[Theorem~2.7, (2.28)]{JKSY}, the $j$-th piece of the Hodge filtration is
\[
 \sum_{k=0}^j F_{j-k}\cD\big(B_k(c) f^{-c-k}\big),
\]
where $\cD$ is the ring of germs of differential operators on $\C^n$ at $0$ and $F_\bullet\cD$ is its order filtration. Formula~\eqref{eq:I} follows by applying operators of order at most one and adding the term for $k=j+1$. See also \cite[(10)]{Zha} and \cite[Corollary~2.8]{JKSY}. In computations it suffices to apply $P_{c+j,i}$ to generators of $I_j(c)$, since
\[
 P_{b,i}(hg)=hP_{b,i}(g)+fg\partial_i h.
\]

For the second formula, \cite[(2.29)]{JKSY} gives
\[
 F_jV^c\widetilde{\mathcal B}_f
 =\sum_{k\leq j} F_{j-k}\cD\big(B_k(c)\partial_t^k\delta_f\big).
\]
Since $\partial_i\delta_f=-f_i\partial_t\delta_f$, taking the coefficient of $\partial_t^j\delta_f$ gives
\begin{equation}\label{eq:expansion}
 \N_j(c)=\sum_{r\geq0}J^r B_{j-r}(c)
         =\sum_{r=0}^j J^r B_{j-r}(c)\qquad(j\geq0).
\end{equation}
Indeed, $J\subset B_0(c)$ since $1-w_i+\sigma\geq c$, so the term with $r=j$ contains all subsequent terms. This proves the assertions.
\end{proof}

\subsection{Variation of the coefficient}
Fix $M\geq1$ and an interval $U$ as in Corollary~\ref{cor:finite}.
By \eqref{eq:expansion}, we have
\begin{equation}\label{eq:interval}
 B_j(c)=B_j(\alpha)=:B_j,\qquad
 \N_j(c)=\N_j(\alpha)=:N_j\quad(0\leq j\leq M)
\end{equation}
for every $c\in U$. All intervals of coefficients will be understood to consist of rational numbers.

\begin{lemma}\label{lem:length}
For $0\leq j\leq M$ the ideals $I_j(c)$ and $N_j$ have the same colength for every $c\in U$.
\end{lemma}

\begin{proof}
We give the argument since it explains how the two ideals arise from the same filtered module. Let $\mathcal B_f=R[\partial_t]\delta_f$ be the ordinary graph module with $F_j$ given by order at most $j$ in $\partial_t$. In $\mathcal B_f/V^c\mathcal B_f$ put
\[
 e_i=[\partial_t^i\delta_f],\quad E_j=\sum_{i=0}^j R e_i,\quad E_{-1}=0,\quad s=-\partial_t t .
\]
The coefficient of $\partial_t^j\delta_f$ in $F_jV^c\mathcal B_f$ ranges over $N_j$. Indeed, \cite[(2.30)]{JKSY} identifies this filtered piece with the intersection of the microlocal one with $\mathcal B_f$. The terms with $0\leq k\leq j$ in \cite[(2.29)]{JKSY} already give all the coefficients, by the finite sum in \eqref{eq:expansion}. Hence
\[
 R/N_j\simeq E_j/E_{j-1}
\]
via $1\mapsto e_j$. In particular the $E_j$ have finite length.

Before passing to the quotient by $V^c$, consider the exact sequence
\[
 0\longrightarrow F_{j-1}\mathcal B_f
 \xrightarrow{s+c} F_j\mathcal B_f
 \xrightarrow{\ \pi_j\ } R\longrightarrow0,
\]
where
\[
 \pi_j(\partial_t^i\delta_f)=\frac{Q_i(c)}{Q_j(c)} f^{j-i}\qquad(0\leq i\leq j).
\]
Here $Q_i(c)=\prod_{l=0}^{i-1}(c+l)$ and $Q_0(c)=1$.
Indeed, $(s+c)\partial_t^i\delta_f
=(c+i)\partial_t^i\delta_f-f\partial_t^{i+1}\delta_f$.
Since $c+i\ne0$, the term of lowest $\partial_t$-order shows that
the first map is injective. The same relations successively eliminate
all generators except $\partial_t^j\delta_f$, which maps to $1$.
By \cite[Theorem~2.4, (2.17)]{JKSY} we have
$\pi_j(F_jV^c\mathcal B_f)=I_j(c)$, as $\lceil cD\rceil=D$
and $Q_j(c)$ is a nonzero scalar. Passing to the quotient therefore
gives
\[
 R/I_j(c)\simeq E_j/(s+c)E_{j-1}.
\]
Finally, $s+c$ acts injectively on $\mathcal B_f/V^c\mathcal B_f$. Indeed, a nonzero class has an initial term of $V$-index $\beta<c$, on which $s+c$ acts by $c-\beta$ plus a nilpotent operator. The two quotients therefore have the same length.
\end{proof}

\begin{lemma}\label{lem:parameter}
Fix $0\leq b\leq j\leq M$ and suppose $I_b(c)=N_b$ throughout
$U$. If $I_j(c)$ takes the same value at $j-b+1$ distinct points
of $U$, then $I_j(c)=N_j$ for all $c\in U$.

Moreover, there exists $0<\delta\leq\delta_0$ such that, for each
$0\leq j\leq M$ and each $c\in(\alpha-\delta,\alpha)$,
\[
 I_j(c)=I_j(\alpha)
 \quad\Longleftrightarrow\quad
 I_j(c')=N_j\ \text{for every }c'\in U .
\]
\end{lemma}

\begin{proof}
Let $K$ denote the common value and put $r=j-b$. Choose generators
of $N_b$ and of $B_{b+1},\ldots,B_j$. At each step of \eqref{eq:I},
the product rule allows us to apply the operators to the chosen
generators, and the degree in $c$ increases by at most one.
We thus obtain generators of $I_j(c)$ polynomial in $c$ of degree
at most $r$. Their images in $R/K$
vanish at $r+1$ points, hence identically. Thus $I_j(c)\subseteq K$
throughout the interval, with equality by Lemma~\ref{lem:length}.

Put $C_b=N_b$ and $C_l=B_l$ for $b<l\leq j$. For $0\leq t\leq r$
and $g\in C_{j-t}$, the polynomial
\[
 P_{c+j-1,i_t}\cdots P_{c+j-t,i_1}(g)
\]
takes values in $K$, where the empty product is the identity.
Its coefficient of $c^t$ is $(-1)^t f_{i_1}\cdots f_{i_t}g$.
Consequently $N_j=\sum_{t=0}^r J^t C_{j-t}\subseteq K$ by
\eqref{eq:N}. Lemma~\ref{lem:length} gives equality again.

Taking $b=0$, we see that if the family is nonconstant, the value
$I_j(\alpha)$ occurs at most $j$ times, including the endpoint.
Choose $\delta$ so that $(\alpha-\delta,\alpha)$ omits the other
occurrences for each of the finitely many nonconstant families.
For a constant family the first assertion identifies its value
with $N_j$. This proves the second assertion.
\end{proof}

For the converse passage from a single equality $I_j(\alpha)=N_j$ to left continuity, we use \cite[Corollary~1.4]{DY}. To apply this result take the weighted homogeneous polynomial $f$ on $\mathbf A^n$. The origin is its only critical point, by contraction under the weighted dilations. Off the origin both ideals are the unit ideal by the smooth case. Their equality can thus be tested at the origin. The algebraic filtrations defining the ideals analytify to the corresponding analytic filtrations, and equality of the stalks can be tested after completion. Thus $I_j(\alpha)=N_j$ implies that $I_j$ is left continuous at
$\alpha$. Applying Lemma~\ref{lem:parameter} with $b=0$ gives
\begin{equation}\label{eq:dy}
 I_j(\alpha)=N_j\quad\Longrightarrow\quad
 I_j(c)=N_j\quad\text{for all }c\in U.
\end{equation}
We will use \eqref{eq:dy} only to pass from condition \textup{(i)} of Theorem~\ref{thm:main} to the hypothesis \eqref{eq:constant} below.

\subsection{The Milnor algebra}
Let $A=R/J$ and $S_0=\C[x_1,\ldots,x_n]$. Since the partial
derivatives have no common zero outside the origin, their ideal in
$S_0$ contains a power of $(x_1,\ldots,x_n)$. Thus $S_0/(f_1,\ldots,f_n)=A$
by taking finite Taylor expansions. Choose homogeneous polynomial
representatives $u_1,\ldots,u_\mu$ of a homogeneous basis of $A$.
Write $\rho_b=\wt(u_b)$ and $F^\nu=\prod_i f_i^{\nu_i}$.

\begin{lemma}\label{lem:colon}
The polynomials $F^\nu u_b$ form a $\C$-basis of $S_0$. For $0\leq j\leq M$, those satisfying
\begin{equation}\label{eq:threshold}
 \rho_b+|\nu|\geq\alpha+j-\sigma
\end{equation}
form a basis of the polynomial part of $N_j$. In particular, if $v\in\C^n$ is nonzero and $f_v=\partial_v f=\sum_i v_i f_i$, then
\begin{equation}\label{eq:colon}
 (N_j:f_v^e)=N_{j-e}\qquad(0\leq e\leq j).
\end{equation}
\end{lemma}

\begin{proof}
The partial derivatives form a homogeneous regular sequence in the polynomial ring, since their only common zero is the origin. Reduction modulo $J$ and induction on the weight give spanning. The Koszul resolution gives
\[
 \sum_b T^{\rho_b}=\prod_{i=1}^n\frac{1-T^{1-w_i}}{1-T^{w_i}}.
\]
Multiplying by $\prod_i(1-T^{1-w_i})^{-1}$ proves linear independence by comparison of dimensions in each weight.

If \eqref{eq:threshold} holds, take $r=|\nu|$ in the first sum in \eqref{eq:expansion}. Conversely, a homogeneous element of $B_{j-r}$ involves only basis vectors satisfying
\[
 \rho_b+|\nu|\ \geq\ \rho_b+\sum_i(1-w_i)\nu_i\ \geq\ \alpha+j-r-\sigma .
\]
Multiplication by a product of $r$ partial derivatives gives \eqref{eq:threshold}.

Thus, writing $y_i=f_i$ and $\mathfrak n=(y_1,\ldots,y_n)\subset\C[y_1,\ldots,y_n]$, we have
\[
 N_j\cap S_0
 =\bigoplus_b \mathfrak n^{\max\{0,\ceil{\alpha+j-\sigma-\rho_b}\}}u_b .
\]
Taking the colon by a nonzero linear form in the $y_i$ lowers a positive exponent by one. This proves \eqref{eq:colon} for polynomials. The ideals involved contain powers of $\m$, so the same calculation with finite Taylor polynomials proves it in $R$.
\end{proof}

Multiplication by $f_i$ sends $F^\nu u_b$ to $F^{\nu+e_i}u_b$.
Thus the polynomial part of $J^r$ has basis $F^\nu u_b$ with
$|\nu|\geq r$. It follows that the products $F^\nu$ with $|\nu|=r$
form a free basis of $J^r/J^{r+1}$ over $A$. In comparing their
coefficients we always work modulo $J$.

For $0\leq r\leq j$ we also have
\begin{equation}\label{eq:meet}
 N_j\cap J^r=J^r N_{j-r}.
\end{equation}
Indeed, in the basis of Lemma~\ref{lem:colon} the intersection is
given by \eqref{eq:threshold} and $|\nu|\geq r$. Removing $r$
factors $f_i$ from such a vector gives a basis
vector of $N_{j-r}$, and multiplying back gives the converse. Since
both sides contain a power of $\m$, the polynomial calculation
also gives the equality in $R$.

\begin{lemma}\label{lem:socle}
The socle $0:_A\m$ of $A$ has dimension one and weight $S=n-2\sigma$. Multiplication gives a perfect pairing
\[
 A_\lambda\times A_{S-\lambda}\longrightarrow A_S.
\]
\end{lemma}
\begin{proof}
Computing $\operatorname{Tor}_n^{S_0}(A,\C)$
with the Koszul complex on the $f_i$ gives one copy of $\C$ in
weight $\sum_i(1-w_i)=n-\sigma$. Computing it instead with the
Koszul complex on the $x_i$ gives $0:_A\m$ with weights increased
by $\sigma$. Thus the socle has dimension one and weight $n-2\sigma$.
For $0\ne u\in A_\lambda$ take the largest $r$ for which
$\m^r u\ne0$. Then $0\ne\m^r u\subseteq 0:_A\m$. Choose $v\in\m^r$ with
$vu\ne0$. Only the component of $v$ of weight $S-\lambda$ can
contribute to $vu$. This proves nondegeneracy in both factors.
\end{proof}

\begin{lemma}\label{lem:power}
Let $K$ be a nonzero ideal of $R$. If $\m\partial_i K\subseteq K$
for all $i$, then $K$ is a power of $\m$.
\end{lemma}
\begin{proof}
We claim that $\m^{|\nu|}\partial^\nu K\subseteq K$ for every
multi-index $\nu$. This is clear for $|\nu|=0$. Given the assertion
for $|\nu|=r$, take $g\in K$ and $h\in\m^r$. Then
\[
 x_jh\partial^{\nu+e_i}g
 =x_j\partial_i(h\partial^\nu g)-(x_j\partial_i h)\partial^\nu g
 \in K
\]
since $h\partial^\nu g\in K$ and $x_j\partial_i h\in\m^r$.
As the $x_j h$ generate $\m^{r+1}$, the induction is complete.
Choose $g\in K$ of least order $a$. If $x^\nu$ occurs in its
initial form, then $|\nu|=a$ and $\partial^\nu g(0)\ne0$. Thus $\partial^\nu g$ is a unit and
$\m^a=\m^a\partial^\nu g\subseteq K\subseteq\m^a$.
\end{proof}

\section{Powers of the maximal ideal and successive derivatives}\label{sec:two}

Keep $M=p+1$ and the interval $U$ of Corollary~\ref{cor:finite}.
We first show that condition \textup{(ii)} of Theorem~\ref{thm:main}
implies both \textup{(i)} and \textup{(iii)}. We use the colon formula
to pass to lower levels and the equality of colengths to go back up.

\begin{proposition}\label{prop:power}
Suppose $N_p=\m^a$. Then \eqref{eq:lower} holds for every $c\in U$,
and $I_{p+1}(c)=N_{p+1}$ on $U$.
\end{proposition}
\begin{proof}
Choose $i$ such that $\ord_\m f_i=d-1$. By \eqref{eq:colon},
\[
 N_{p-j}=(\m^a:f_i^j)=\m^{\max\{a-j(d-1),0\}}\qquad(0\leq j\leq p),
\]
since order is additive on products. Fix $c$ in the interval.
Starting with $I_0(c)=N_0$, suppose $I_k(c)=N_k=\m^s$ for $k\leq p$.
Since $f\in\m J$ and $\m\partial_i(\m^s)\subseteq\m^s$, we obtain
\[
 I_{k+1}(c)\subseteq B_{k+1}+J\m^s=N_{k+1}
\]
from \eqref{eq:I} and \eqref{eq:N}. Equality follows from
Lemma~\ref{lem:length}, completing the induction.
\end{proof}

\subsection{The first proper ideal}
We next determine the index $m$ in Corollary~\ref{cor:finite}.
If $\alpha+M-\sigma\leq1$, then $B_{M-1}=R$ and all the preceding
ideals, including $I_{M-1}(c)$, are equal to $R$ on $U$. In this case
$m=M$, $q=0$, and Proposition~\ref{prop:power} gives $I_M(c)=N_M$
on $U$.

Suppose $\alpha+M-\sigma>1$. Write
\begin{equation}\label{eq:q}
 \alpha+M-\sigma=q+\eta,\qquad q\in\Z_{\geq1},\qquad 0<\eta\leq1.
\end{equation}
Since $\alpha\leq1$ and $\sigma>0$, we have $q\leq M$.
Put $m=M-q$. Then $B_j=R$ for $0\leq j<m$ and
$B_{m+r}=H_{\eta+r}$ for $0\leq r\leq q$. We claim that for all
$c\in U$,
\begin{equation}\label{eq:G}
 I_m(c)=N_m=H_\eta+J=:G .
\end{equation}
If $m=0$, this follows from $J\subseteq B_0$. Otherwise
$I_{m-1}(c)=N_{m-1}=R$. Applying $P_{c+m-1,i}$ to $1$ gives
$-(c+m-1)f_i$, and $f\in J$. Thus \eqref{eq:I} and \eqref{eq:N}
give \eqref{eq:G}. As $H_\eta+J\subseteq\m$, these $m,q$ are
precisely the integers in Corollary~\ref{cor:finite}.

So far we have made no assumption on $I_M$. If $I_M$ is left
continuous at $\alpha$, it takes the same value at infinitely
many points of $U$. Lemma~\ref{lem:parameter} then gives
\begin{equation}\label{eq:constant}
 I_M(c)=N_M\qquad(c\in U).
\end{equation}
We first consider what can be read off from a single differentiation.

\begin{lemma}\label{lem:qone}
With $G=N_m$ as above, we have
\begin{equation}\label{eq:fcolon}
 (N_{m+1}:f)=(G:\m).
\end{equation}
In particular, if $q=1$ and \eqref{eq:constant} holds, then
$N_{M-1}$ is a power of $\m$.
\end{lemma}

\begin{proof}
Since $f\in J$, \eqref{eq:meet} gives
\[
 fh\in N_{m+1}\quad\Longleftrightarrow\quad fh\in JG .
\]
Since $J\subseteq G$, we have
\[
 J/JG\simeq (J/J^2)\otimes_{R/J}R/G .
\]
Thus the images of the $f_j$ form a basis of $J/JG$ over $R/G$.
Euler's identity
$fh=\sum_j w_j f_j x_j h$ shows that $fh\in JG$ if and only if
$x_jh\in G$ for all $j$. This proves \eqref{eq:fcolon}.

If $q=1$ and \eqref{eq:constant} holds, then $I_m(c)=G$ and
$I_{m+1}(c)=N_{m+1}$. For $g\in G$,
both $P_{c+m,i}(g)$ and $f_i g$ belong to $N_{m+1}$. Hence
$f\partial_i g\in N_{m+1}$, and \eqref{eq:fcolon} gives
$\m\partial_i G\subseteq G$. Apply Lemma~\ref{lem:power}.
\end{proof}

\subsection{The two highest coefficients}
Suppose now that $q\geq2$. For $v\in\C^n$ put $f_{vv}=\partial_v^2 f$ and $P_{b,v}=f\partial_v-bf_v$.

\begin{lemma}\label{lem:polar}
Under \eqref{eq:constant}, for every $g\in G$ and every constant vector $v$ we have
\begin{align}
 f\big((q-1)g f_{vv}+2 f_v\partial_v g\big)&\in N_{m+2},\label{eq:sub}\\
 ff_{vv}&\in N_{m+1}.\label{eq:second}
\end{align}
\end{lemma}
\begin{proof}
We may assume $v\ne0$. By \eqref{eq:I}, \eqref{eq:G} and
\eqref{eq:constant}, the polynomial
\[
 P_{c+m+q-1,v}\cdots P_{c+m,v}(g)
\]
takes values in $N_M$ for all $c\in U$. To compute its two
highest coefficients it is convenient to set $T=-c-m-(q-1)/2$.
All coefficients in $T$ belong to $N_M$ by interpolation modulo
$N_M$. For $0\leq r<q$ the factor $P_{c+m+r,v}$ is
\[
 T f_v+f\partial_v+\big((q-1)/2-r\big)f_v .
\]
The coefficient of $T^q$ is $f_v^qg$. For the coefficient of
$T^{q-1}$ we choose the constant term in just one factor.
Since $\sum_{r=0}^{q-1}((q-1)/2-r)=0$, this coefficient is
\[
 f\sum_{r=0}^{q-1} f_v^{q-1-r}\partial_v(f_v^r g)
 = f f_v^{q-2}\left(qf_v\partial_v g+\binom q2 f_{vv}g\right).
\]
By \eqref{eq:colon}, cancelling $f_v^{q-2}$ lowers the index
from $M$ to $m+2$. Dividing by $q/2$ gives \eqref{eq:sub}.
Taking $g=f_v\in G$ gives $(q+1)ff_v f_{vv}\in N_{m+2}$.
Cancel $f_v$ once more to obtain \eqref{eq:second}.
\end{proof}

\section{The case of unequal weights}\label{sec:unequal}

We use the coordinates of Lemma~\ref{lem:norm}. The following
proposition is the main step in the proof.

\begin{proposition}\label{prop:unequal}
If $L<W$ and $I_M$ is left continuous at $\alpha$, then $\alpha+M-\sigma\leq2$.
\end{proposition}

Throughout this section we assume, to the contrary, that $L<W$,
$I_M$ is left continuous at $\alpha$ and $q\geq2$ in \eqref{eq:q}.
Fix variables $x,z$ of
weights $L,W$, respectively. By \eqref{eq:second} and
\eqref{eq:fcolon}, $xf_{zz}\in G$. This is nonzero by
Lemma~\ref{lem:norm} and has weight $1+L-2W<1-W$, whereas every
nonzero homogeneous element of $J$ has weight at least $1-W$.
Since $G=H_\eta+J$, we obtain
\begin{equation}\label{eq:bound}
 \eta\leq1+L-2W<1-W,\qquad G=H_\eta .
\end{equation}

Put $a_0=\ceil{\eta/W}$. This is the least ordinary degree of a
monomial in $H_\eta$, since $z^{a_0}\in H_\eta$ and every monomial of
degree less than $a_0$ has weight at most $(a_0-1)W<\eta$. Moreover
$a_0\leq d-1$ since $J\subseteq H_\eta$.

For any monomial $g\in H_\eta$ of ordinary degree $a_0$, put
$\lambda=\wt(g)$ and
\begin{equation}\label{eq:P}
 P=(q-1)g f_{zz}+2 f_z\partial_z g .
\end{equation}
If $s=\deg_z g$ and $t=\deg_z f_z$, the leading coefficient of
$P$ in $z$ is that of $gf_z$ multiplied by $(q-1)t+2s>0$.
In particular $P\ne0$. We claim that
\begin{equation}\label{eq:two}
 fP\in J^2H_\eta,\qquad \m P\subseteq J .
\end{equation}
By \eqref{eq:sub}, $fP$ belongs to
$N_{m+2}=H_{2+\eta}+JH_{1+\eta}+J^2H_\eta$.
Since $\lambda\leq a_0W<\eta+W$, its weight
$2+\lambda-2W$ is less than $2+\eta-W$. Thus only the last
summand contributes. The second inclusion follows by comparing
coefficients in $J/J^2$ using Euler's identity.

If $W=1/2$, then $\eta\leq L$ and $a_0=1$. Taking $g=x$ gives
$fx\in J^2\m$, since $z$ occurs only in a square. Setting all
quadratic variables equal to zero gives $xh\in J_h^2\m_h$, where
$h$ is the residual function, $J_h$ its Jacobian ideal and $\m_h$
the maximal ideal in the remaining variables. This is impossible
since $e=\ord h\geq3$ and $e+1<2e-1$. Hence $W<1/2$.

\begin{lemma}\label{lem:range}
For every monomial $g\in H_\eta$ of ordinary degree $a_0$, the
polynomial $P$ in \eqref{eq:P} belongs to $J$.
\end{lemma}
\begin{proof}
If $P\notin J$, then $[P]$ is a nonzero socle element by
\eqref{eq:two}. As $\wt(P)=\lambda+1-2W$, Lemma~\ref{lem:socle} gives
\begin{equation}\label{eq:soc}
 \lambda=S-1+2W=\sum_{x_i\ne z}(1-2w_i)
 \leq a_0W\leq(d-1)W\leq1-L .
\end{equation}
The summand corresponding to $x$ is $1-2L$, and each other term is at least
$1-2W\geq L$ by \eqref{eq:axis}, since $d\geq3$.
If $n\geq3$, we get
$1-L\geq\lambda\geq1-2L+(n-2)L\geq1-L$.
Thus $n=3$, the weights are $L,W,W$ and $2W+L=1$. Since $3W>1$ and $d\geq3$, every term of $f$
is divisible by $x$. Thus on the plane
$x=0$ only $f_x$ can be nonzero among the partial derivatives,
and its zero locus there has dimension at least one. This contradicts
isolation.

We are left with $f=f(x,z)$. Now $\lambda=1-2L$ and
\begin{equation}\label{eq:strict}
 1-2L>(d-2)W
\end{equation}
by $(d-1)W+L\leq1$ and $W>L$. Since $\lambda\leq a_0W$ and $a_0\leq d-1$,
we get $a_0=d-1$ and
$\eta>(d-2)W$. Write \eqref{eq:two} homogeneously as
\[
 fP=U f_x^2+V f_xf_z+T f_z^2,\qquad U,V,T\in H_\eta.
\]
Since $dW\geq1$, the required weight of $U$ is
$1-2W\leq(d-2)W<\eta$. Thus $U=0$ and
$f_z\mid fP$. Since $f_x,f_z$ are relatively prime, Euler's
identity gives $\gcd(f,f_z)\mid x$. If $x\nmid f_z$, we get
$f_z\mid P$, a contradiction. Otherwise isolation on the $z$-axis
forces the term $xz^{d-1}$. Now the required weight of $V$ is
$1-W-L=(d-2)W<\eta$, so $f_z^2\mid fP$. Since $f$ is reduced,
$\gcd(f,f_z^2)=\gcd(f,f_z)$ up to a unit, and this divides $x$
and hence $f_z$. Again $f_z\mid P$, a contradiction.
\end{proof}

\begin{proof}[Completion of the proof of Proposition~\ref{prop:unequal}]
Choose the least $k\in\{0,\ldots,a_0\}$ such that
$g=x^{a_0-k}z^k\in H_\eta$. Such a $k$ exists since $z^{a_0}\in H_\eta$.
If $k>0$, then $xg/z\notin H_\eta$, so $\lambda-W+L<\eta$.
By Lemma~\ref{lem:range}, write $P=\sum_i f_i C_i$ homogeneously.
In the expression $fP=(\sum_j w_j x_j f_j)(\sum_i f_i C_i)$,
compare the coefficients of $f_xf_i$ modulo $J^3$. By
\eqref{eq:two} these coefficients lie in $H_\eta$ modulo $J$.
Since $J\subseteq H_\eta$, we obtain
\[
 Lx C_i+w_i x_i C_x\in H_\eta .
\]
Here $C_x$ denotes the coefficient of $f_x$, and for $x_i=x$
we have doubled the coefficient of $f_x^2$.
These expressions have weight $\lambda-2W+L+w_i\leq\lambda-W+L<\eta$, so all
vanish. Taking $x_i=x$ first gives $C_x=0$ and then $C_i=0$
for every $i$, contrary to $P\ne0$.

Thus $x^{a_0}\in H_\eta$, so $a_0L\geq\eta$. Every monomial of degree
$a_0$ belongs to $H_\eta$, whence $H_\eta=\m^{a_0}$. Applying
Lemma~\ref{lem:range} to all such monomials and reducing
\eqref{eq:P} modulo $J$ gives $\m^{a_0} f_{zz}\subseteq J$.
But $[f_{zz}]\ne0$ in $A$ since $1-2W<1-W$. Its complementary
weight is
\[
 S-1+2W\geq1-2L>(d-2)W\geq(a_0-1)W,
\]
where the strict inequality follows from \eqref{eq:axis} and
$W>L$. Every monomial of that weight has degree at least $a_0$.
This contradicts the perfect pairing of Lemma~\ref{lem:socle}.
\end{proof}

\section{Completion of the proof}\label{sec:finish}

\begin{proposition}\label{prop:equal}
Suppose that all the weights are equal, $q\geq2$ and $I_M$ is left continuous at $\alpha$. Then $N_{M-1}$ is a power of $\m$.
\end{proposition}
\begin{proof}
The common weight is $1/d$. Put $a_0=\ceil{d\eta}$.
Then $B_{m+r}=\m^{a_0+rd}$ and $G=\m^{a_0}+J$.
By \eqref{eq:second} and \eqref{eq:fcolon}, $\m f_{vv}\subseteq G$
for all $v$. Polarization gives $\m f_{ik}\subseteq G$ for all
$i,k$. Since $\m^{a_0}$ is stable under the operators $x_j\partial_i$,
so is $G$. Since $\ord_\m J=d-1$, Lemma~\ref{lem:power} gives
\[
 G=\m^s,\qquad s=\min\{a_0,d-1\}.
\]

Take a monomial $g$ of ordinary degree $s$. The left hand side
of \eqref{eq:sub}, if nonzero, has degree $2d-2+s$ and belongs to
\[
 N_{m+2}=\m^{2d+a_0}+J\m^{d+a_0}+J^2\m^s .
\]
Since $s\leq a_0$, only the last summand contributes in this degree.
Since $ff_v\partial_v g\in J^2$ and $q\geq2$, this gives
\begin{equation}\label{eq:hom}
 ff_{vv}g\in J^2 .
\end{equation}
Comparing coefficients in $J/J^2$ by Euler's identity and
polarizing in $v$, we obtain
\[
 x_j f_{ik}g\in J\cap\m^{d-1+s}=J\m^s,
\]
where the equality holds since $J$ is generated in degree $d-1$.
Thus $x_j\partial_i(f_k g)=x_jf_{ik}g+f_k x_j\partial_i g$
belongs to $J\m^s$, so $J\m^s$ is stable under all $x_j\partial_i$.
Another application of Lemma~\ref{lem:power} gives
$J\m^s=\m^{d-1+s}$. Multiplying by further powers of $\m$ and
using \eqref{eq:N}, we get
\[
 N_{m+r}=\m^{s+r(d-1)}\qquad(0\leq r\leq q),
\]
since $a_0+rd\geq s+r(d-1)$. Take $r=q-1$.
\end{proof}

\begin{proof}[Proof of Theorem~\ref{thm:main} and Corollary~\ref{cor:descent}]
Put $M=p+1$ and $u=\alpha+M-\sigma$. We first prove that
\[
 I_M\text{ is left continuous at }\alpha
 \quad\Longleftrightarrow\quad N_{M-1}\text{ is a power of }\m .
\]
The reverse implication, together with \eqref{eq:lower}, is
Proposition~\ref{prop:power}. For the forward implication,
$N_{M-1}=R$ if $u\leq1$. If $1<u\leq2$, apply
Lemma~\ref{lem:qone}. If $u>2$, Proposition~\ref{prop:unequal}
forces all the normalized weights to be equal, and
Proposition~\ref{prop:equal} applies.

The second assertion of Lemma~\ref{lem:parameter} now gives
Corollary~\ref{cor:descent}.
For Theorem~\ref{thm:main}, \eqref{eq:dy} gives left continuity
from \textup{(i)}, hence \textup{(ii)}. Proposition~\ref{prop:power}
gives both \textup{(i)} and \textup{(iii)} from \textup{(ii)},
and \textup{(iii)} implies \textup{(ii)} by definition.
\end{proof}

\begin{proof}[Proof of Corollary~\ref{cor:finite}]
If $m=M$, then $N_{M-1}=R$ and all three conditions hold by
Proposition~\ref{prop:power}. If $m<M$, we have $I_m(c)=N_m$
on $U$ by \eqref{eq:G}, independently of any assumption on $I_M$.
Applying Lemma~\ref{lem:parameter} with $b=m$ and $j=M$ proves
\textup{(i)} $\Rightarrow$ \textup{(ii)}, since $M-m+1=q+1$.
Condition \textup{(ii)} implies left continuity at $\alpha$, so
the descent argument above gives \textup{(iii)}. Conversely,
Proposition~\ref{prop:power} gives \textup{(ii)} and \eqref{eq:lower}
on all of $U$ from \textup{(iii)}. Clearly \textup{(ii)} implies
\textup{(i)}.
\end{proof}

\begin{remark}
For $n=1$ the assertion about descent of left continuity follows directly from \cite[Proposition~7.1]{MP19}. Indeed, for $D=d\{0\}$ one has $I_j(cD)=(x^{\ceil{dc}-1})$ for every $j\geq0$. The reducedness assumption in the comparison with $\V$ is important here.
\end{remark}

\begin{example}\label{ex:cusp}
We return to $f=x^2+y^3$, with weights $1/2,1/3$.
Take $\alpha=1$ and $U=(5/6,1]\cap\Q$. All monomial weights are
multiples of $1/6$, so the $B_j(c)$ are constant on $U$.
For $c\in U$ we have $B_0(c)=\m$, $J=(x,y^2)$ and
$B_1(c)\subseteq J\m$. Proposition~\ref{prop:power} with $p=0$ gives
\[
 I_1(c)=\N_1(c)=J\m=(x^2,xy,y^3).
\]
Since $B_2(c)$ is generated by monomials of weight greater than $2$,
\eqref{eq:N} gives
\[
 \N_2(c)=(x^3,x^2y,xy^3,y^5).
\]
For $I_2(c)$, put $b=c+1$. By \eqref{eq:I} the following elements belong to $I_2(c)$.
\begin{align*}
 P_{b,x}(y^3)&=-2bxy^3, &
 P_{b,y}(xy)&=x^3-(3c+2)xy^3,\\
 P_{b,y}(x^2)&=-3b x^2y^2, &
 P_{b,x}(xy)&=y^4-(2c+1)x^2y .
\end{align*}
Hence $K=(x^3,x^2y^2,xy^3,y^4-(2c+1)x^2y)\subseteq I_2(c)$.
Both $K$ and $\N_2(c)$ contain $Q=(x^3,x^2y^2,xy^3,y^5)$.
In fact $y^5\in K$ by multiplying the last generator by $y$.
Modulo $Q$ the two ideals are lines, generated respectively by
$y^4-(2c+1)x^2y$ and $x^2y$, since both classes are nonzero and
annihilated by $\m$. Thus $K$ and $\N_2(c)$ have equal colength.
Since $K\subseteq I_2(c)$, Lemma~\ref{lem:length} gives $K=I_2(c)$.
This proves the formulas in the introduction. At $c=5/6$ we have
$B_0(c)=R$ and $I_1(c)=J$, which explains the strict inequality at
the left endpoint.
\end{example}

\end{document}